\documentclass[11pt,a4paper]{article}

\usepackage{amsmath,amssymb,amsthm}
\usepackage{mathtools}
\usepackage[margin=1in]{geometry}
\usepackage{enumitem}
\usepackage{hyperref}

\theoremstyle{plain}
\newtheorem{theorem}{Theorem}[section]
\newtheorem{lemma}[theorem]{Lemma}
\newtheorem{proposition}[theorem]{Proposition}
\newtheorem{corollary}[theorem]{Corollary}
\theoremstyle{definition}
\newtheorem{example}[theorem]{Example}
\newtheorem{remark}[theorem]{Remark}

\DeclareMathOperator{\CC}{C}
\DeclareMathOperator{\RR}{R}

\newcommand{\eps}{\varepsilon}
\newcommand{\Kmulti}{K_{n_1,\dots,n_m}}

\title{The fashion game on complete multipartite graphs}

\author{%
Yuki Goto\thanks{Master's Program in Computer Science, Degree Programs in
Systems and Information Engineering, Graduate School of Science and
Technology, University of Tsukuba, Tsukuba, Ibaraki, Japan.
E-mail: \texttt{s2520617@u.tsukuba.ac.jp}}
\and
Yoshio Sano\thanks{Department of Computer Science, Institute of Systems and
Information Engineering, University of Tsukuba, Tsukuba, Ibaraki, Japan.
E-mail: \texttt{sano@cs.tsukuba.ac.jp}}%
}

\date{}

\begin{document}

\maketitle

\begin{abstract}
In the fashion game, every vertex of a graph is a player that chooses one of
$k$ actions.
A conformist wants to agree with its neighbors, and a rebel wants
to differ from them.
The utility of an instance is the largest possible value of the minimum
utility of a player.
We study the fashion game on complete multipartite graphs.
When every part contains a conformist, we show that the utility is positive if
and only if an explicit quantity $\Lambda(T)$ is positive, and that it then
equals $\Lambda(T)$.
This quantity $\Lambda(T)$ depends only on the numbers of conformists
and rebels in the parts, and it can be computed in polynomial time.
For $k=2$, both statements hold for every instance, but not in general for
$k\ge3$.
For every fixed $k$, the utility can be computed in polynomial time.
We also prove that the utility is always at least $-2$, with sharp refinements
in terms of the parities of the orders of the parts, and we determine it for
complete bipartite graphs and for the cocktail party graphs.
\end{abstract}



\section{Introduction}\label{sec:intro}

The fashion game was proposed by Young~\cite{Young1998} and
Jackson~\cite{Jackson2008}, and Cao and Yang~\cite{CaoYang2014} studied it
rigorously as a network extension of Matching Pennies.
An instance of the fashion game is a triple $(G,T,k)$, where $G=(V,E)$ is a simple
graph whose vertices are the players, $T\colon V\to\{\CC,\RR\}$ is a
\emph{type function}, and $k\ge2$ is the number of actions.
A player $v$ is a \emph{conformist} if $T(v)=\CC$ and a \emph{rebel} if
$T(v)=\RR$.
For an \emph{action profile} $\pi\colon V\to\{1,\dots,k\}$ and $v\in V$,
let $L(v,\pi)$ be the set of neighbors $w$ of $v$ with $\pi(w)=\pi(v)$ if $v$
is a conformist and with $\pi(w)\ne\pi(v)$ if $v$ is a rebel, and let
$D(v,\pi)=N_G(v)\setminus L(v,\pi)$, where $N_G(v)$ is the neighborhood of
$v$ in $G$.
The \emph{utility} of $v$ is $u_k(v,\pi,G,T)=|L(v,\pi)|-|D(v,\pi)|$, and the
\emph{utility} of $\pi$ and the \emph{utility} of $(G,T,k)$ are
\[
  u_k(\pi,G,T)=\min_{v\in V}u_k(v,\pi,G,T),\qquad
  u_k(G,T)=\max_{\pi}u_k(\pi,G,T).
\]
An action profile $\pi$ with $u_k(\pi,G,T)\ge t$ is called a \emph{$t$-AP$(k)$}.
Let $(\pi_{-v},i)$ be the action profile that agrees with $\pi$ on $V\setminus\{v\}$
and assigns $i$ to $v$.
An action profile $\pi$ is called a \emph{pure Nash equilibrium} if
$u_k(v,\pi,G,T)\ge u_k(v,(\pi_{-v},i),G,T)$ for all $v\in V$ and $i\in\{1,\dots,k\}$,
that is, if no player can increase its utility by changing only its own
action.
For $k=2$, an action profile is a pure Nash equilibrium if and only if it is a
$0$-AP$(2)$, since a player that switches to the other action changes its
utility from $u$ to $-u$~\cite{CaoYang2014}.
Wang and Lin~\cite{WangLin2024} call a $0$-AP$(k)$ a pure Nash equilibrium for
every $k$.
We keep the two notions apart, and hence their results on pure Nash
equilibria with $k\ge3$ actions are results on $0$-AP$(k)$ in our terms.
An instance is \emph{conformist} (resp.\ \emph{rebel}) if $T(v)=\CC$ (resp.\
$T(v)=\RR$) for every $v\in V$, and \emph{hybrid} otherwise.

Cao and Yang~\cite{CaoYang2014} proved that it is NP-complete to decide
whether a hybrid instance with two actions has a pure Nash equilibrium.
See~\cite{Cao2013,Cao2018,Cao2019,Zhang2018} for related models,
\cite{RamaziRiehlCao2016} for best-response dynamics, and~\cite{Vanelli2020}
for coordinating and anti-coordinating agents on complete graphs.
Shen and Lin~\cite{ShenLin2020} introduced the utility for $k=2$, determined it
for paths, cycles, and complete graphs, gave a linear-time algorithm for trees,
and proved that deciding whether $u_2(G,T)\ge t$ is NP-complete in hybrid
graphs for every fixed $t\ge-2$ (see also~\cite{ShenLin2022}).
Wang and Lin~\cite{WangLin2024} extended the model to $k\ge3$.
They determined $u_k(G,T)$ for paths, cycles, and complete graphs, studied
rebel planar graphs with three actions via defective
colorings~\cite{CowenGoddardJesurum1997}, and proved that deciding whether
$u_k(G,T)\ge t$ is NP-complete in hybrid graphs for all fixed $k\ge3$ and
$t\ge-2$.
They asked for $u_k(G,T)$ on further classes of graphs, and whether $u_k(G,T)$
is bounded below by a constant.
For $t=0$ the problem is related to classical partitions: a $0$-AP$(k)$ of a
rebel instance is a majority $k$-coloring~\cite{KreutzerEtAl2017}, which for
$k=2$ is an unfriendly partition~\cite{AharoniMilnerPrikry1990}, and a
$0$-AP$(2)$ of a conformist instance that uses both actions is a satisfactory
partition~\cite{GerberKobler2000,BazganTuzaVanderpooten2006}.
For rebel instances on regular graphs, the utility is determined by the minimum
defect of a $k$-coloring (Section~\ref{sec:concluding}).

In this paper, we study complete multipartite graphs, which are exactly the graphs with no
induced $K_1\cup K_2$.
They include the complete graphs and the complete
bipartite graphs.
Throughout, $G=\Kmulti$ has parts $V_1,\dots,V_m$, where $m\ge2$ and
$n_a=|V_a|\ge1$, and two vertices are adjacent if and only if they lie in
different parts.
We write $[m]=\{1,\dots,m\}$, and we put $n=\sum_{a\in[m]} n_a$ and $d_a=n-n_a$, the degree of the vertices of $V_a$.
For a type function $T$ on $G$, let $c_a$ and $r_a$ be the numbers of conformists and
rebels in $V_a$, let $\Delta_a=c_a-r_a$, and let
\[
  \Lambda(T)=\max_{\eps\in\{-1,1\}^m}\ \min_{a\in[m]}\
  \eps_a\sum_{b\in[m]\setminus\{a\}}\eps_b\Delta_b .
\]
If every part contains a conformist, we show that $u_k(G,T)\ge1$ if and only if
$\Lambda(T)\ge1$, and that then $u_k(G,T)=\Lambda(T)$ (Theorem~\ref{thm:main}).
For $k=2$, both statements hold for every $T$ (Proposition~\ref{prop:k2}).
For $k\ge3$, they do not hold in general, and $u_k(G,T)-\Lambda(T)$ can be arbitrarily large
(Example~\ref{ex:need-conformist}).
For every fixed $k$, $u_k(G,T)$ can be computed in polynomial time for every
$T$ (Proposition~\ref{prop:xp}).
We also prove that $u_k(G,T)\ge-2$ for every instance
(Theorem~\ref{thm:bounds}), which answers the second question of Wang and Lin
for complete multipartite graphs.
Finally, we determine $u_k(G,T)$ for every $T$ and every $k\ge2$ when $G$ is a
complete bipartite graph $K_{n_1,n_2}$ (Theorem~\ref{thm:bipartite}) or a
cocktail party graph $K_{2,\dots,2}$ (Theorem~\ref{thm:size2}).

\section{Preliminaries}\label{sec:prelim}

In this section, we first collect basic facts on the utilities of the players on complete
multipartite graphs, which we use throughout the paper.

\begin{lemma}[\cite{ShenLin2020,WangLin2024}]\label{lem:delta}
For every instance $(G,T,k)$, $u_k(G,T)\le\delta(G)$, where $\delta(G)$ is the
minimum degree of $G$, with equality if $T$ is the conformist type function
(take a constant action profile).
\end{lemma}

For $G=\Kmulti$, we have $\delta(G)=n-\max_{a\in[m]} n_a$.
For an action profile $\pi$, $a\in[m]$, and $i\in\{1,\dots,k\}$, let $s_a(i)$ be the
number of vertices of $V_a$ that take the action $i$, and put
$\sigma_a(i)=2s_a(i)-n_a$.
Thus $\sum_{i=1}^{k}s_a(i)=n_a$, $|\sigma_a(i)|\le n_a$, and
$\sigma_a(i)\equiv n_a\pmod2$.

\begin{lemma}\label{lem:utility}
Let $G=\Kmulti$ be a complete multipartite graph with parts $V_1,\dots,V_m$,
let $T$ be a type function on $G$, and let $k\ge2$.
Let $\pi$ be an action profile, and let $v\in V_a$ with $\pi(v)=i$.
Then
\[
  u_k(v,\pi,G,T)=\sum_{b\in[m]\setminus\{a\}}\sigma_b(i)
  =2\Bigl(\sum_{b\in[m]}s_b(i)-s_a(i)\Bigr)-d_a
\]
if $v$ is a conformist, and $u_k(v,\pi,G,T)$ is equal to
$-\sum_{b\in[m]\setminus\{a\}}\sigma_b(i)$ if $v$ is a rebel.
\end{lemma}

\begin{proof}
The neighbors of $v$ are the $d_a$ vertices outside $V_a$, and
$\sum_{b\in[m]\setminus\{a\}}s_b(i)=\sum_{b\in[m]}s_b(i)-s_a(i)$ of them take the action $i$.
Hence a conformist $v$ has utility
$2\sum_{b\in[m]\setminus\{a\}}s_b(i)-d_a=\sum_{b\in[m]\setminus\{a\}}\sigma_b(i)$, and a rebel $v$ has utility
$-\sum_{b\in[m]\setminus\{a\}}\sigma_b(i)$.
\end{proof}

\begin{lemma}\label{lem:parity}
Let $G=\Kmulti$ be a complete multipartite graph with parts $V_1,\dots,V_m$,
let $T$ be a type function on $G$, and let $k\ge2$.
Let $\pi$ be an action profile.
\begin{enumerate}[label=\textup{(\alph*)},itemsep=1pt]
  \item $u_k(v,\pi,G,T)\equiv d_a\pmod2$ for every $v\in V_a$.
        Hence $u_k(G,T)\equiv d_a\pmod2$ for the part $V_a$ that contains a
        vertex of minimum utility under an optimal action profile.
        In particular, $u_k(G,T)$ is even if all $d_a$ are even, and odd if all $d_a$ are
        odd.
  \item If a conformist and a rebel of the same part take the same action,
        then $u_k(\pi,G,T)\le0$.
\end{enumerate}
\end{lemma}

\begin{proof}
By Lemma~\ref{lem:utility}, (a) follows from $\sigma_b(i)\equiv n_b\pmod2$ and
$\sum_{b\in[m]\setminus\{a\}}n_b=d_a$, and in (b) the two utilities are negatives of each
other.
\end{proof}

\begin{lemma}\label{lem:lower}
Let $G=\Kmulti$ be a complete multipartite graph with parts $V_1,\dots,V_m$,
let $T$ be a type function on $G$, and let $k\ge2$.
For each $\eps\in\{-1,1\}^m$, there exists an action profile $\pi_\eps$ that
uses only the actions $1$ and $2$ and satisfies
$u_k(v,\pi_\eps,G,T)=\eps_a\sum_{b\in[m]\setminus\{a\}}\eps_b\Delta_b$ for all $a\in[m]$
and all $v\in V_a$.
In particular, $u_k(G,T)\ge\Lambda(T)$ for every $k\ge2$.
\end{lemma}

\begin{proof}
If $\eps_a=1$, let the conformists of $V_a$ take the action $1$ and its rebels
the action $2$.
If $\eps_a=-1$, do the opposite.
Then $\sigma_a(1)=\eps_a\Delta_a=-\sigma_a(2)$ for every $a$.
Let $v\in V_a$.
If $\eps_a=1$, then by Lemma~\ref{lem:utility} a conformist $v$ has utility
$\sum_{b\in[m]\setminus\{a\}}\sigma_b(1)$ and a rebel $v$ has utility
$-\sum_{b\in[m]\setminus\{a\}}\sigma_b(2)$, and both are equal to $\sum_{b\in[m]\setminus\{a\}}\eps_b\Delta_b$.
If $\eps_a=-1$, then Lemma~\ref{lem:utility} shows in a similar way that
both utilities are equal to $-\sum_{b\in[m]\setminus\{a\}}\eps_b\Delta_b$.
\end{proof}

Since $\pi_\eps$ and $\pi_{-\eps}$ give the same utilities, the maximum in the
definition of $\Lambda(T)$ is over $2^{m-1}$ sign vectors.
With $D_\eps=\sum_{b\in[m]}\eps_b\Delta_b$ we have
$\eps_a\sum_{b\in[m]\setminus\{a\}}\eps_b\Delta_b=\eps_aD_\eps-\Delta_a$.

\begin{lemma}\label{lem:balanced}
Let $G=\Kmulti$ be a complete multipartite graph with parts $V_1,\dots,V_m$,
let $T$ be a type function on $G$, and let $k\ge2$.
Let $\tau_1,\dots,\tau_m\in\{-1,0,1\}$ with $\tau_a\equiv n_a\pmod2$ for every
$a\in[m]$.
Then some action profile $\pi$ using only the actions $1$ and $2$ satisfies
\[
  |u_k(v,\pi,G,T)|=\Bigl|\sum_{b\in[m]\setminus\{a\}}\tau_b\Bigr|
\]
for all $a\in[m]$ and all $v\in V_a$.
In particular,
\[
  u_k(G,T)\ge-\max_{a\in[m]}\Bigl|\sum_{b\in[m]\setminus\{a\}}\tau_b\Bigr|.
\]
\end{lemma}

\begin{proof}
Let any $(n_a+\tau_a)/2$ vertices of $V_a$ take the action $1$ and the other
$(n_a-\tau_a)/2$ vertices the action $2$.
Then $\sigma_a(1)=\tau_a=-\sigma_a(2)$, and hence
$\sum_{b\in[m]\setminus\{a\}}\sigma_b(1)=\sum_{b\in[m]\setminus\{a\}}\tau_b=-\sum_{b\in[m]\setminus\{a\}}\sigma_b(2)$,
and Lemma~\ref{lem:utility} gives the claim.
\end{proof}

\begin{theorem}\label{thm:structure}
Let $G=\Kmulti$ be a complete multipartite graph with parts $V_1,\dots,V_m$,
let $T$ be a type function on $G$, and let $k\ge2$.
Let $t\ge1$ and let $\pi$ be a $t$-AP$(k)$.
\begin{enumerate}[label=\textup{(\roman*)},itemsep=1pt]
  \item For every $a\in[m]$, all conformists of $V_a$ take the same action.
        If $c_a\ge1$, we call this action the \emph{conformist action} of
        $V_a$ and denote it by $\gamma_a$.
  \item The conformists of $G$ take at most two actions in total, that is,
        $|\{\gamma_a:c_a\ge1\}|\le2$.
  \item If $c_a\ge1$, then no rebel of $V_a$ takes $\gamma_a$, and hence
        $s_a(\gamma_a)=c_a$ and $\sigma_a(\gamma_a)=\Delta_a$.
\end{enumerate}
\end{theorem}

\begin{proof}
(i) A conformist of $V_a$ taking the action $i$ has utility
$2\sum_{b\in[m]\setminus\{a\}}s_b(i)-d_a\ge1$, and hence $\sum_{b\in[m]\setminus\{a\}}s_b(i)>d_a/2$.
Since $\sum_{i=1}^{k}\sum_{b\in[m]\setminus\{a\}}s_b(i)=d_a$, at most one $i$ has this
property.

(ii) Suppose that three parts $V_{a_1},V_{a_2},V_{a_3}$ with conformists have
pairwise distinct actions $i_j=\gamma_{a_j}$, and let $x_j$ be the number of
vertices of $G$ that take $i_j$.
As in (i), $x_j\ge\sum_{b\in[m]\setminus\{a_j\}}s_b(i_j)>(n-n_{a_j})/2$.
Since the actions $i_j$ are distinct and the parts $V_{a_j}$ are distinct,
\[
  n\ \ge\ x_1+x_2+x_3\ >\ \frac{3n-(n_{a_1}+n_{a_2}+n_{a_3})}{2}\ \ge\ n,
\]
a contradiction.

(iii) Since $t\ge1$, Lemma~\ref{lem:parity}~(b) shows that no rebel of $V_a$
takes $\gamma_a$.
\end{proof}

\section{Main results}\label{sec:main}

We prove our results for general complete multipartite graphs in
Subsection~\ref{sec:multipartite}, and we determine the utility for complete
bipartite graphs and for cocktail party graphs in
Subsections~\ref{sec:bipartite} and~\ref{sec:equal}.

\subsection{Complete multipartite graphs}\label{sec:multipartite}

\begin{theorem}\label{thm:main}
Let $G=\Kmulti$ be a complete multipartite graph with parts $V_1,\dots,V_m$,
let $T$ be a type function on $G$ with $c_a\ge1$ for every $a\in[m]$, and let
$k\ge2$.
Then $u_k(G,T)\ge1$ if and only if $\Lambda(T)\ge1$, and in that case
$u_k(G,T)=\Lambda(T)$.
Moreover, if $\Lambda(T)\le0$, then $u_k(G,T)\le0$.
\end{theorem}

\begin{proof}
By Lemma~\ref{lem:lower}, it suffices to show that a $t$-AP$(k)$ $\pi$ with
$t\ge1$ gives $\Lambda(T)\ge t$.
By Theorem~\ref{thm:structure}, every part $V_a$ has a conformist action
$\gamma_a$ with $\sigma_a(\gamma_a)=\Delta_a$, and at most two of these actions
are distinct.
If all conformist actions are the same action $g$, then a conformist of $V_a$
has utility $\sum_{b\in[m]\setminus\{a\}}\sigma_b(g)=\sum_{b\in[m]\setminus\{a\}}\Delta_b\ge t$ for every
$a$, and hence $\eps=(1,\dots,1)$ gives $\Lambda(T)\ge t$.
Otherwise there are two conformist actions $g_1\ne g_2$.
Let $\eps_a=1$ if
$\gamma_a=g_1$ and $\eps_a=-1$ if $\gamma_a=g_2$.
Let $\eps_a=1$.
If $\eps_b=1$ and $b\ne a$, then $\sigma_b(g_1)=\Delta_b$.
If $\eps_b=-1$, then
only rebels of $V_b$ take $g_1$, and hence $\sigma_b(g_1)\le2r_b-n_b=-\Delta_b$.
Hence, for a conformist of $V_a$,
\[
  t\ \le\ \sum_{b\in[m]\setminus\{a\}}\sigma_b(g_1)\ \le\ \sum_{b\in[m]\setminus\{a\}}\eps_b\Delta_b
  \ =\ \eps_a\sum_{b\in[m]\setminus\{a\}}\eps_b\Delta_b .
\]
If $\eps_a=-1$, exchanging the roles of $g_1$ and $g_2$ gives
$t\le\eps_a\sum_{b\in[m]\setminus\{a\}}\eps_b\Delta_b$ in a similar way.
Therefore $\Lambda(T)\ge t$.
\end{proof}

\begin{example}\label{ex:two-hubs}
The second case of the proof occurs.
Let $G=K_{5,3,3}$ with exactly one conformist in each part.
Then $(\Delta_1,\Delta_2,\Delta_3)=(-3,-1,-1)$.
Up to sign, the values of
\[
  \min_{a\in[m]}\eps_a\sum_{b\in[m]\setminus\{a\}}\eps_b\Delta_b
\]
are $-4$ for $\eps=(1,1,1)$, $-2$ for $(1,1,-1)$ and $(1,-1,1)$, and $2$ for
$(1,-1,-1)$.
Thus $u_k(G,T)=\Lambda(T)=2$ for every $k\ge2$, attained by $\pi_\eps$ with
$\eps=(1,-1,-1)$.
A $2$-AP$(k)$ in which all conformists take the same action would give
$\min_{a\in[m]}\sum_{b\in[m]\setminus\{a\}}\Delta_b\ge2$, as in the proof of
Theorem~\ref{thm:main}, but this minimum is $-4$.
Therefore, in this instance, the conformists take exactly two actions in
every $2$-AP$(k)$.
\end{example}

\begin{corollary}\label{cor:k-free}
Let $G=\Kmulti$ be a complete multipartite graph with parts $V_1,\dots,V_m$,
and let $T$ be a type function on $G$ with $c_a\ge1$ for every $a\in[m]$.
If $u_2(G,T)\ge1$, then
$u_k(G,T)=u_2(G,T)$ for every $k\ge2$.
\end{corollary}

\begin{corollary}\label{cor:all-positive-bias}
Let $G=\Kmulti$ be a complete multipartite graph with parts $V_1,\dots,V_m$,
and let $T$ be a type function on $G$.
If $\Delta_a\ge0$ for every $a\in[m]$, then
\[
  \Lambda(T)=\sum_{b\in[m]}\Delta_b-\max_{a\in[m]}\Delta_a
  =\min_{a\in[m]}\sum_{b\in[m]\setminus\{a\}}\Delta_b .
\]
If $\Delta_a>0$ for every $a\in[m]$, then $u_k(G,T)=\Lambda(T)$ for every
$k\ge2$.
\end{corollary}

\begin{proof}
Let $\Delta_a\ge0$ for every $a\in[m]$.
The vector $\eps=(1,\dots,1)$ gives the value
\[
  \min_{a\in[m]}\sum_{b\in[m]\setminus\{a\}}\Delta_b\ \ge\ 0 .
\]
If $\eps$ is not constant, say $\eps_a=1$ and $\eps_{a'}=-1$, then the values
at $a$ and $a'$ are $D_\eps-\Delta_a$ and $-D_\eps-\Delta_{a'}$, whose sum is
$-\Delta_a-\Delta_{a'}\le0$.
Therefore the value of $\eps$ is at most $0$, which proves the first
statement.
Suppose that $\Delta_a>0$ for every $a\in[m]$.
Then $c_a\ge1$ for every $a\in[m]$, and $\Lambda(T)\ge m-1\ge1$ by the first
statement.
Therefore $u_k(G,T)=\Lambda(T)$ for every $k\ge2$ by Theorem~\ref{thm:main}.
\end{proof}

\begin{proposition}\label{prop:k2}
Let $G=\Kmulti$ be a complete multipartite graph with parts $V_1,\dots,V_m$,
and let $T$ be any type function on $G$.
Then $u_2(G,T)\ge1$ if and only if $\Lambda(T)\ge1$, and in that case
$u_2(G,T)=\Lambda(T)$.
\end{proposition}

\begin{proof}
By Lemma~\ref{lem:lower}, it suffices to show that a $t$-AP$(2)$ $\pi$ with
$t\ge1$ gives $\Lambda(T)\ge t$.
For $a\in[m]$, put $F_a=\sum_{b\in[m]\setminus\{a\}}\sigma_b(1)$.
Since $\sigma_b(2)=-\sigma_b(1)$ for every $b$, Lemma~\ref{lem:utility} shows
that a vertex of $V_a$ has utility $F_a$ if it is a conformist with the
action $1$ or a rebel with the action $2$, and utility $-F_a$ otherwise.
All utilities are at least $t\ge1$, and hence $F_a\ne0$.
Let $\eps_a\in\{-1,1\}$ be
the sign of $F_a$.
If $\eps_a=1$, then the conformists of $V_a$ take the action $1$ and its rebels
take the action $2$, and hence $\sigma_a(1)=c_a-r_a=\Delta_a$.
If $\eps_a=-1$, then the conformists of $V_a$ take the action $2$ and its rebels take the
action $1$, and hence $\sigma_a(1)=r_a-c_a=-\Delta_a$.
Hence $\pi=\pi_\eps$, and every vertex of $V_a$ has utility
$\eps_aF_a=\eps_a\sum_{b\in[m]\setminus\{a\}}\eps_b\Delta_b\ge t$.
Therefore $\Lambda(T)\ge t$.
\end{proof}

Thus, for $k=2$, the hypothesis $c_a\ge1$ in Theorem~\ref{thm:main} is not needed.
For $k\ge3$ it is needed, as the following example shows.

\begin{example}\label{ex:need-conformist}
Let $k\ge3$.
In each of the following instances, $u_k(G,T)\ge1$ but
$u_k(G,T)\ne\Lambda(T)$.

(a) Let $(n_1,n_2,n_3)=(4,2,1)$, let $V_1$ consist of one conformist $x$ and
three rebels, and let $V_2$ and $V_3$ consist of rebels.
Then $(\Delta_1,\Delta_2,\Delta_3)=(-2,-2,-1)$, and the sign vectors
$(1,1,1)$, $(1,1,-1)$, $(1,-1,1)$, and $(1,-1,-1)$ give $-4$, $-1$, $0$, and
$0$.
Hence $\Lambda(T)=0$, and $u_2(G,T)=0$ by Lemma~\ref{lem:lower} and
Proposition~\ref{prop:k2}.
However, $u_k(G,T)\ge1$: let $x$ and both vertices of $V_2$ take the action
$1$, the vertex of $V_3$ the action $2$, and the rebels of $V_1$ the action
$3$.
Then $\sigma_1=(-2,-4,2)$, $\sigma_2=(2,-2,-2)$, and $\sigma_3=(-1,1,-1)$ on
the first three actions. Hence, by Lemma~\ref{lem:utility} the utility is $1$ for
$x$, $3$ for the rebels of $V_1$ and $V_2$, and $6$ for the vertex of $V_3$.
Here the rebel-only part $V_3$ has no conformist action and takes an
action of its own, where its vertex has the maximum utility $d_3$.

(b) The difference $u_k(G,T)-\Lambda(T)$ can be arbitrarily large.
Let $s\ge3$ and $(n_1,n_2,n_3)=(1,s,s+1)$, let $V_1=\{y\}$ and $V_2$ consist
of rebels, and let $V_3$ consist of one conformist $x$ and $s$ rebels.
Then $(\Delta_1,\Delta_2,\Delta_3)=(-1,-s,1-s)$, and the four sign vectors of
(a) give $1-2s$, $-1$, $1$, and $1-s$. Hence $u_2(G,T)=\Lambda(T)=1$ by
Proposition~\ref{prop:k2}.
We show that $u_k(G,T)=s-1$.
Let $x$ and the vertices of $V_2$ take the action $1$, let $y$ take the action
$2$, and let the rebels of $V_3$ take the action $3$.
Then the utility is $s-1$ for $x$, $s$ for the vertices of $V_2$, $2s+1$ for
$y$, and $s+1$ for the rebels of $V_3$.
Conversely, let $\pi$ be any action profile.
By Lemma~\ref{lem:parity}~(a), the utility of $x$ is congruent to $d_3=s+1$
modulo $2$, and it is equal to $s+1$ only if all neighbors of $x$ take
$\pi(x)$.
In that case $\pi(y)=\pi(x)$, and $x$ and all vertices of $V_2$ are neighbors
of $y$ with the action $\pi(y)$, and hence $y$ has utility at most
$(2s+1)-2(s+1)=-1$.
Hence $u_k(\pi,G,T)\le s-1$.

(c) Some part may even consist of conformists only.
Let $(n_1,n_2,n_3,n_4)=(1,5,5,5)$, let $V_1=\{x\}$ consist of a conformist,
and let $V_2$, $V_3$, and $V_4$ consist of rebels.
Then $(\Delta_1,\dots,\Delta_4)=(1,-5,-5,-5)$.
If $\eps_1=1$ and exactly $j$ of $\eps_2,\eps_3,\eps_4$ are equal to $-1$,
then $D_\eps=10j-14$, and $\min_{a\in[m]}(\eps_aD_\eps-\Delta_a)$ is $-15$, $-5$,
$-1$, and $-11$ for $j=0,1,2,3$, respectively.
Hence $\Lambda(T)=-1$, and $u_2(G,T)\le0$ by Proposition~\ref{prop:k2}.
However, $u_k(G,T)\ge1$.
Let $x$, four vertices of $V_2$, and four vertices of $V_3$ take the action
$1$, let the fifth vertex of $V_2$ and all vertices of $V_4$ take the action
$2$, and let the fifth vertex of $V_3$ take the action $3$.
Then $x$ has $8$ of its $15$ neighbors at its own action, and hence its utility is
$1$.
Every vertex of $V_2\cup V_3$ with the action $1$ or $2$ has $5$ of its $11$
neighbors at its own action, and hence its utility is $1$.
The vertices of $V_4$ have utility $9$, and the vertex of $V_3$ with the
action $3$ has utility $11$.
\end{example}

\begin{proposition}\label{prop:poly}
Let $G=\Kmulti$ be a complete multipartite graph with parts $V_1,\dots,V_m$,
let $T$ be a type function on $G$, and let $W=\sum_{a\in[m]}|\Delta_a|$.
Given $\Delta_1,\dots,\Delta_m$, the number $\Lambda(T)$ can be computed in
$O(m(W+1)^2\log(W+2))$ time.
In particular, since $W\le n$, the number $\Lambda(T)$ can be computed in
$O(mn^2\log n)$ time for $n\ge2$.
\end{proposition}

\begin{proof}
All partial sums $\sum_{a\in[j]}\eps_a\Delta_a$ lie in $[-W,W]$, and
$\Lambda(T)$ also lies in $[-W,W]$.
Fix $t$, and let $E_a(D)=\{\eps\in\{-1,1\}:\eps D-\Delta_a\ge t\}$.
Since $\eps_a\sum_{b\in[m]\setminus\{a\}}\eps_b\Delta_b=\eps_aD_\eps-\Delta_a$, we have
$\Lambda(T)\ge t$ if and only if some integer $D\in[-W,W]$ and some $\eps$ with
$\eps_a\in E_a(D)$ for every $a$ satisfy $\sum_{a\in[m]}\eps_a\Delta_a=D$.
For a fixed $D$, the sets $R_0=\{0\}$ and
$R_j=\{x+\eps\Delta_j:x\in R_{j-1},\ \eps\in E_j(D)\}\subseteq[-W,W]$ are
computed in $O(m(W+1))$ time, and we check whether $D\in R_m$.
Trying all $D$ decides whether $\Lambda(T)\ge t$ in $O(m(W+1)^2)$ time, and a
binary search over $t\in[-W,W]$ computes $\Lambda(T)$.
\end{proof}

The running time in Proposition~\ref{prop:poly} is polynomial in $W$, and
hence in the number of vertices, but not in the bit length of the numbers
$\Delta_a$.
In the following results, an instance on a complete multipartite graph is given
by the graph $G$ with its $n$ vertices and by the types of the vertices.

For $k\ge3$ and every fixed $t\ge-2$, deciding whether $u_k(G,T)\ge t$ is
NP-complete for general hybrid graphs~\cite[Theorem~4.8]{WangLin2024}.
For complete multipartite graphs we have the following.

\begin{corollary}\label{cor:poly}
Given an instance $(G,T,k)$ on a complete multipartite graph in which every
part contains a conformist, and an integer $t\ge1$, one can decide in
polynomial time whether $u_k(G,T)\ge t$.
\end{corollary}

\begin{proof}
Two vertices lie in the same part if and only if they are equal or
nonadjacent. Hence the parts and the numbers $\Delta_a$ can be found in polynomial time.
Since $t\ge1$, Theorem~\ref{thm:main} shows that $u_k(G,T)\ge t$ if and only
if $\Lambda(T)\ge t$.
Now apply Proposition~\ref{prop:poly}.
\end{proof}

If $k$ is fixed, the hypothesis on $T$ can be dropped, at the cost of a running
time that depends on $k$.

\begin{proposition}\label{prop:xp}
For every fixed $k\ge2$, given an instance $(G,T,k)$ on a complete
multipartite graph with $n$ vertices, the number $u_k(G,T)$ can be computed in
time $n^{O(k)}$ for every type function $T$.
\end{proposition}

\begin{proof}
As in the proof of Corollary~\ref{cor:poly}, we may assume that the parts and
the numbers $c_a$ and $r_a$ are known.
For an action profile and $i\in\{1,\dots,k\}$, let $x_i=\sum_{a\in[m]} s_a(i)$ be the number of vertices
that take the action $i$.
By Lemma~\ref{lem:utility}, a vertex of $V_a$ with the action $i$ has utility
$2(x_i-s_a(i))-d_a$ if it is a conformist and $d_a-2(x_i-s_a(i))$ if it is a
rebel.

Fix an integer $t$ and nonnegative integers $x_1,\dots,x_k$ with sum $n$.
For $a\in[m]$, let $S_a$ be the set of vectors $(y_1,\dots,y_k)$ of
nonnegative integers with sum $n_a$ for which there are integers
$0\le e_i\le y_i$ with $\sum_{i=1}^{k}e_i=c_a$ such that
$2(x_i-y_i)-d_a\ge t$ whenever $e_i>0$, and $d_a-2(x_i-y_i)\ge t$ whenever
$e_i<y_i$.
Here $y_i$ and $e_i$ stand for the numbers of vertices and of conformists of
$V_a$ with the action $i$.
For each $i$, the admissible values of $e_i$ form an interval of integers.
This interval is empty if $y_i>0$ and neither a conformist nor a rebel of
$V_a$ with the action $i$ has utility at least $t$.
Hence a vector lies in $S_a$ if and only if all these intervals are nonempty
and $c_a$ lies between the sum of their lower ends and the sum of their upper
ends.
By the formulas above, there is a $t$-AP$(k)$ in which $x_i$ vertices take the
action $i$ for every $i$ if and only if
$(x_1,\dots,x_k)=\sum_{a\in[m]}\mathbf{y}_a$ for some $\mathbf{y}_a\in S_a$.
The existence of such vectors can be decided by computing the sets $R_0=\{\mathbf{0}\}$ and
\[
  R_j=\bigl\{\mathbf{z}+\mathbf{y}:\mathbf{z}\in R_{j-1},\
  \mathbf{y}\in S_j\bigr\}\cap\{0,1,\dots,n\}^k\qquad(j=1,\dots,m).
\]
Each of the sets $S_a$ and $R_j$ has at most $(n+1)^k$ elements, and hence these sets can be computed in
time $n^{O(k)}$.
Finally, $u_k(G,T)$ is the largest $t\in[-n,n]$ for which such vectors $\mathbf{y}_a$ exist for
one of the at most $(n+1)^k$ choices of $(x_1,\dots,x_k)$.
\end{proof}

\begin{theorem}\label{thm:bounds}
Let $G=\Kmulti$ be a complete multipartite graph with parts $V_1,\dots,V_m$.
For every type function $T$ on $G$ and every $k\ge2$, $u_k(G,T)\ge-2$.
Moreover:
\begin{enumerate}[label=\textup{(\roman*)},itemsep=1pt]
  \item if $q=0$, then $u_k(G,T)\ge0$, that is, $(G,T,k)$ has a $0$-AP$(k)$, and
  \item if $q$ is even, or if $q=1$, then $u_k(G,T)\ge-1$,
\end{enumerate}
where $q=|\{a\in[m]:n_a\text{ is odd}\}|$.
\end{theorem}

\begin{proof}
Apply Lemma~\ref{lem:balanced} with $\tau_a=0$ if $n_a$
is even and $\tau_a\in\{-1,1\}$ if $n_a$ is odd.
If $q$ is even, choose signs such that $\sum_{b\in[m]}\tau_b=0$.
Then $\bigl|\sum_{b\in[m]\setminus\{a\}}\tau_b\bigr|=|\tau_a|\le1$ for every $a\in[m]$, and
$\sum_{b\in[m]\setminus\{a\}}\tau_b=0$ for every $a\in[m]$ if $q=0$.
If $q=1$, let $\tau_{a_0}=1$ for the part $V_{a_0}$ of odd order.
Then $\sum_{b\in[m]}\tau_b=1$ and $\bigl|\sum_{b\in[m]\setminus\{a\}}\tau_b\bigr|\le1$ for every $a\in[m]$.
If $q$ is odd, choose signs such that $\sum_{b\in[m]}\tau_b\in\{-1,1\}$.
Then $\bigl|\sum_{b\in[m]\setminus\{a\}}\tau_b\bigr|\le2$ for every $a\in[m]$.
\end{proof}

\begin{remark}\label{rem:bounds-attained}
All the bounds in Theorem~\ref{thm:bounds} are attained.
The bound $-1$ in~(ii) is attained for even $q$ by $K_{1,1}$ with one
conformist and one rebel: the two players have utilities $1$ and $-1$ if they
take the same action, and $-1$ and $1$ otherwise.
For $q=1$, the bound $-1$ is attained by $K_{1,2}$ in which the part of order
$1$ consists of a conformist $x$ and the part of order $2$ consists of rebels.
Indeed, under every action profile $\pi$, a rebel with the action $\pi(x)$ has
utility $-1$, and if no rebel takes $\pi(x)$, then $x$ has utility $-2$.
The bound $0$ in~(i) is attained by $K_{2,2}$ with one part of conformists and
one part of rebels.
Indeed, all utilities are even and at most $2$.
If all of them were positive, a conformist would have both rebels at its own
action, and these rebels would have utility at most $0$.
The bound $-2$ is attained by the instance of
Proposition~\ref{prop:minus-two} below.
\end{remark}

Since a $0$-AP$(2)$ is a pure Nash equilibrium~\cite{CaoYang2014},
Theorem~\ref{thm:bounds}~(i) for $k=2$ gives a pure Nash equilibrium whenever
all parts have even order, and Lemma~\ref{lem:lower} gives one whenever
$\Lambda(T)\ge0$.

\begin{proposition}\label{prop:minus-two}
Let $G=K_{3,1,1}$ with parts $V_1=\{v_1,v_2,v_3\}$, $V_2=\{x\}$, and
$V_3=\{y\}$, and let $v_1,v_2,v_3$ be rebels and $x,y$ conformists.
Then $u_k(G,T)=-2$ for every $k\ge2$.
\end{proposition}

\begin{proof}
The degrees $d_1=2$ and $d_2=d_3=4$ are even.
Hence $u_k(G,T)$ is even by Lemma~\ref{lem:parity}~(a), and $u_k(G,T)\ge-2$ by Theorem~\ref{thm:bounds}.
It therefore suffices to show that there is no $0$-AP$(k)$.
Suppose that $\pi$ is one, and let $i_0=\pi(x)$ and $j_0=\pi(y)$.
Then $\sigma_2(i)=1$ if $i=i_0$ and $\sigma_2(i)=-1$ otherwise, and
$\sigma_3(j)=1$ if $j=j_0$ and $\sigma_3(j)=-1$ otherwise.
If $i_0=j_0$, a vertex of $V_1$ taking $i_0$ would have utility
$-\sigma_2(i_0)-\sigma_3(i_0)=-2$.
Hence $s_1(i_0)=0$, $\sigma_1(i_0)=-3$, and
$x$ has utility $\sigma_1(i_0)+\sigma_3(i_0)=-2$, a contradiction.
If $i_0\ne j_0$, then $x$ has utility
$\sigma_1(i_0)+\sigma_3(i_0)=\sigma_1(i_0)-1\ge0$, and hence
$s_1(i_0)\ge2$.
Likewise $s_1(j_0)\ge2$, which contradicts $n_1=3$.
\end{proof}

For $K_n$, all of whose parts have order one, a hybrid type function has a
part consisting of one rebel, and hence Theorem~\ref{thm:main} does not apply.
The bounds of Theorem~\ref{thm:bounds} agree with the values found by Wang and
Lin~\cite[Theorem~2.6]{WangLin2024}: for instance, if $n\ge3$ is even, $k\ge3$,
and $0<c\le r$, where $c$ and $r$ are the numbers of conformists and rebels,
then $u_k(K_n,T)=-1$, which is the bound of Theorem~\ref{thm:bounds}~(ii) with
$q=n$.

\begin{proposition}\label{prop:rebel-many}
Let $G=\Kmulti$ be a complete multipartite graph with parts $V_1,\dots,V_m$,
and let $T$ be the rebel type function on $G$.
Then for every $k\ge m$, $u_k(G,T)=\delta(G)$.
\end{proposition}

\begin{proof}
Let every vertex of $V_a$ take the action $a$.
Then, by Lemma~\ref{lem:utility}, a vertex of $V_a$ has utility
\[
  -\sum_{b\in[m]\setminus\{a\}}\sigma_b(a)=\sum_{b\in[m]\setminus\{a\}}n_b=d_a .
\]
The upper bound is Lemma~\ref{lem:delta}.
\end{proof}

\begin{proposition}\label{prop:rebel-partition}
Let $G=\Kmulti$ be a complete multipartite graph with parts $V_1,\dots,V_m$,
and let $T$ be the rebel type function on $G$.
Then for every $k\ge2$,
\[
  u_k(G,T)\ \ge\ \max_{\mathcal{P}}\ \min_{B\in\mathcal{P}}
  \Bigl(n+\min_{a\in B}n_a-2\sum_{a\in B}n_a\Bigr),
\]
where $\mathcal{P}$ runs over the partitions of $[m]$ into at most $k$ blocks.
In particular, if $n_1=\dots=n_m=s$, then
$u_k(G,T)\ge s(m+1-2\lceil m/k\rceil)$.
\end{proposition}

\begin{proof}
Let $\mathcal{P}=\{B_1,\dots,B_l\}$ with $l\le k$, and let every vertex of
every part $V_a$ with $a\in B_j$ take the action $j$.
Such a vertex has $\sum_{b\in B_j\setminus\{a\}}n_b$ neighbors with its own
action, and hence its utility is $n+n_a-2\sum_{b\in B_j}n_b$.
Taking the minimum over all parts gives the first bound.
If all parts have order $s$, take a partition of $[m]$ into $\min\{k,m\}$
blocks whose sizes differ by at most one.
Its largest block has
$\lceil m/k\rceil$ elements, and a block of size $g$ gives the value
$s(m+1-2g)$.
\end{proof}

\begin{remark}\label{rem:Kn}
For $G=K_n$ the bound reads $u_k(K_n,T)\ge n+1-2\lceil n/k\rceil$, and it is
tight.
For $n\ge3$ and $k\ge3$, this follows from~\cite[Theorem~2.6]{WangLin2024}.
For $n\ge3$ and $k=2$, it follows from~\cite[Theorem~2.3]{ShenLin2020}, which
gives $u_2(K_n,T)=1$ for even $n$ and $u_2(K_n,T)=0$ for odd $n$.
For $n=2$, both sides equal $1$.

For a general complete multipartite graph $G$ and $k=2$, the first bound of
Proposition~\ref{prop:rebel-partition} is equal to $\Lambda(T)$.
Indeed, a sign vector $\eps$ gives the partition of $[m]$ into the nonempty
sets among $B_+=\{a:\eps_a=1\}$ and $B_-=\{a:\eps_a=-1\}$, every partition into
at most two blocks arises in this way, and, since $\Delta_b=-n_b$, a part
$V_a$ with $a\in B_\pm$ has the value
$\eps_a\sum_{b\in[m]\setminus\{a\}}\eps_b\Delta_b=n+n_a-2\sum_{b\in B_\pm}n_b$.
Hence the bound is tight for $k=2$ whenever it is positive, by
Proposition~\ref{prop:k2}.
For $k\ge3$, however, it is not tight in general, since the vertices of one
part may take different actions.
Let $G=K_{2,3,3,3}$, $T$ the rebel type function, and $k=3$.
Then $n=11$.
In a partition of $[4]$ into at most three blocks, either some block contains
two parts of order $3$, and its value is at most $11+3-12=2$, or the three
parts of order $3$ lie in different blocks and the part of order $2$ joins one
of them, giving a block of value $11+2-10=3$.
Thus the bound is $3$.
On the other hand, let the two vertices of $V_1$ take the action $3$, let
$V_2$ have one vertex with the action $2$ and two with the action $3$, and let
each of $V_3$ and $V_4$ have two vertices with the action $1$ and one with the
action $2$.
Then $4$, $3$, and $4$ vertices take the actions $1$, $2$, and $3$, and every
vertex has exactly two
neighbors with its own action. Hence, by Lemma~\ref{lem:utility}, the utilities are
$d_1-4=5$ on $V_1$ and $d_a-4=4$ on the other parts.
Hence $u_3(G,T)\ge4$.
\end{remark}

\subsection{Complete bipartite graphs}\label{sec:bipartite}

We now consider the case $m=2$, that is, $G=K_{n_1,n_2}$.
By Lemma~\ref{lem:utility}, a conformist of $V_1$ taking the action $i$ has
utility $\sigma_2(i)$, a rebel of $V_1$ taking the action $i$ has utility
$-\sigma_2(i)$,
and symmetrically for $V_2$.
Then
\begin{equation}\label{eq:lambda-bip}
  \Lambda(T)=\max\bigl\{\min\{\Delta_1,\Delta_2\},\,
  -\max\{\Delta_1,\Delta_2\}\bigr\}.
\end{equation}
In particular, $\Lambda(T)\ge1$ if and only if $\Delta_1\Delta_2>0$, and, in this case,
we have
\[
  \Lambda(T)=\min\{|\Delta_1|,|\Delta_2|\}.
\]

\begin{theorem}\label{thm:bipartite}
Let $G=K_{n_1,n_2}$, let $T$ be a type function on $G$, and let $k\ge2$.
Consider the following conditions:
\begin{enumerate}[label=\textup{(\alph*)},itemsep=1pt]
  \item $\Delta_1=0$ or $\Delta_2=0$,
  \item both $n_1$ and $n_2$ are even,
  \item $k\ge3$, and for some $a\in\{1,2\}$, $n_a$ is even and $V_a$
        consists of rebels only, while the other part $V_{3-a}$ contains at
        least one rebel.
\end{enumerate}
Then
\[
  u_k(G,T)=
  \begin{cases}
    \min\{|\Delta_1|,|\Delta_2|\} & \text{if }\Delta_1\Delta_2>0,\\
    0 & \text{if }\Delta_1\Delta_2\le0\text{ and at least one of (a)--(c)
        holds},\\
    -1 & \text{if }\Delta_1\Delta_2\le0\text{ and none of (a)--(c) holds}.
  \end{cases}
\]
\end{theorem}

With a third action, a rebel-only part of even order can be split evenly over
two actions that the rebels of the other part avoid.
Hence $k$ enters
only through~(c).
In particular, $u_k(K_{n_1,n_2},T)$ does not depend on $k\ge3$, and if it
differs from $u_2(K_{n_1,n_2},T)$, then (c) holds and the difference is $1$.
Moreover, by Theorem~\ref{thm:bipartite} and~\eqref{eq:lambda-bip},
$u_k(K_{n_1,n_2},T)\ge1$ if and only if $\Lambda(T)\ge1$, and then
$u_k(K_{n_1,n_2},T)=\Lambda(T)$.
Thus, for $m=2$, the conclusion of Theorem~\ref{thm:main} holds for every type
function, unlike in Example~\ref{ex:need-conformist}.

\begin{proof}[Proof of Theorem~\ref{thm:bipartite}]
By Theorem~\ref{thm:bounds}~(ii), $u_k(G,T)\ge-1$, since at most two parts
have odd order.
It therefore suffices to show the following two claims.
\begin{enumerate}[label=\textup{(\Roman*)},itemsep=1pt]
  \item If $\Delta_1\Delta_2>0$, then $u_k(G,T)=\min\{|\Delta_1|,|\Delta_2|\}$.
        Otherwise $u_k(G,T)\le0$.
  \item If $\Delta_1\Delta_2\le0$, then $u_k(G,T)\ge0$ if and only if at least
        one of (a)--(c) holds.
\end{enumerate}

\emph{Proof of (I).}
If $\Delta_1\Delta_2>0$, then $u_k(G,T)\ge\Lambda(T)=\min\{|\Delta_1|,|\Delta_2|\}$
by Lemma~\ref{lem:lower} and~\eqref{eq:lambda-bip}.
It therefore suffices to show that if $u_k(G,T)\ge t\ge1$, then $\Delta_1\Delta_2>0$
and $t\le\min\{|\Delta_1|,|\Delta_2|\}$.
Let $\pi$ be a $t$-AP$(k)$ with $t\ge1$.
If $c_1,c_2\ge1$, then $\Lambda(T)\ge t$ by Theorem~\ref{thm:main}, and the
claim follows from~\eqref{eq:lambda-bip}.
If $c_1\ge1$ and $c_2=0$, then $\Delta_2=-n_2$.
Let $p=\gamma_1$.
Then $\sigma_1(p)=\Delta_1$ and
$\sigma_2(p)\ge t\ge1$.
Hence some vertex of $V_2$ takes $p$.
This vertex is a rebel, and hence $-\sigma_1(p)\ge t$.
Thus $\Delta_1\le-t$ and $t\le\sigma_2(p)\le n_2=-\Delta_2$.
The case $c_1=0$, $c_2\ge1$ is symmetric.
If $c_1=c_2=0$, then $t\le\delta(G)=\min\{-\Delta_1,-\Delta_2\}$ by
Lemma~\ref{lem:delta}.
In all cases $\Delta_1\Delta_2>0$ and $t\le\min\{|\Delta_1|,|\Delta_2|\}$.

\emph{Proof of (II): sufficiency.}
If (a) holds, say $\Delta_1=0$, then $\Lambda(T)=0$ by~\eqref{eq:lambda-bip},
and $u_k(G,T)\ge0$ by Lemma~\ref{lem:lower}.
If (b) holds, then $u_k(G,T)\ge0$ by Theorem~\ref{thm:bounds}~(i).
Suppose that (c) holds, say with $a=1$.
Let half of the vertices of $V_1$ take the action $2$ and the other half the
action $3$, let $\lceil c_2/2\rceil$ conformists of $V_2$ take the action $2$
and the other $\lfloor c_2/2\rfloor$ conformists the action $3$, and let the
rebels of $V_2$ take the action $1$.
Then $\sigma_1(2)=\sigma_1(3)=0$ and $\sigma_1(1)=-n_1$.
Moreover, $\sigma_2(3)\le\sigma_2(2)\le0$, since $2\lceil c_2/2\rceil\le c_2+1\le n_2$
by $r_2\ge1$.
By Lemma~\ref{lem:utility}, the vertices of $V_1$ have utility
$-\sigma_2(2)\ge0$ or $-\sigma_2(3)\ge0$, the conformists of $V_2$ have
utility $0$, and the rebels of $V_2$ have utility $n_1$.

\emph{Proof of (II): necessity.}
Let $\pi$ be a $0$-AP$(k)$ and assume that (a) fails.
Then $\Delta_1\Delta_2<0$, and by symmetry $\Delta_1>0>\Delta_2$.
Thus $c_1\ge1$, and (c) can hold only with $a=2$.

First let $k=2$, and write $\sigma_a=\sigma_a(1)=-\sigma_a(2)$.
A conformist of $V_1$ takes an action $i$ with $\sigma_2(i)\ge0$, and a rebel
of $V_1$ takes one with $\sigma_2(i)\le0$.
Hence $\sigma_2>0$ forces $\sigma_1=\Delta_1$, and $\sigma_2<0$ forces
$\sigma_1=-\Delta_1$.
Similarly, $\sigma_1>0$ forces $\sigma_2=\Delta_2$,
and $\sigma_1<0$ forces $\sigma_2=-\Delta_2$.
If $\sigma_1>0$, then $\sigma_2=\Delta_2<0$, and hence $\sigma_1=-\Delta_1<0$.
If $\sigma_1<0$, then $\sigma_2=-\Delta_2>0$, and hence $\sigma_1=\Delta_1>0$.
Hence $\sigma_1=0$, and then $\sigma_2=0$, since $\sigma_2\ne0$ would force
$\sigma_1=\pm\Delta_1\ne0$.
Therefore $n_1$ and $n_2$ are even, and (b) holds.

Now let $k\ge3$, and suppose first that $n_2$ is odd.
Then every $\sigma_2(i)$ is odd, and $\sigma_2(i)>0$ for at most one $i$,
since $\sigma_2(i)>0$ means $s_2(i)>n_2/2$.
As $c_1\ge1$ and the conformists of $V_1$ have nonnegative utility, there is
exactly one action $p$ with $\sigma_2(p)>0$, all conformists of $V_1$ take $p$,
and no rebel of $V_1$ takes $p$, since it would have utility $-\sigma_2(p)<0$.
Hence $\sigma_1(p)=\Delta_1>0$.
Some vertex of $V_2$ takes $p$, and it is a conformist, since a rebel would
have utility $-\sigma_1(p)<0$.
Hence $s_2(p)\le c_2$ and $\sigma_2(p)\le\Delta_2<0$, a contradiction.
Therefore $n_2$ is even.

Suppose next that $n_1$ is odd.
If $c_2\ge1$, the argument of the previous paragraph with the parts exchanged
gives an action $p$ with $\sigma_1(p)>0$ and $\sigma_2(p)=\Delta_2<0$.
Then only rebels of $V_1$ take $p$, and hence $\sigma_1(p)\le-\Delta_1<0$, a
contradiction.
Therefore $c_2=0$.
If $r_1=0$, let $P=\{i:s_1(i)>0\}$.
For $i\in P$, a conformist of $V_1$ takes $i$, and hence $\sigma_2(i)\ge0$, that is,
$s_2(i)\ge n_2/2>0$.
Hence $|P|\le2$.
Moreover a rebel of $V_2$ takes $i$, and hence $\sigma_1(i)\le0$, that is,
$s_1(i)\le(n_1-1)/2$.
Then $n_1=\sum_{i\in P}s_1(i)\le n_1-1$, a contradiction.
Therefore $r_1\ge1$, and (c) holds with $a=2$.
Finally, if $n_1$ and $n_2$ are both even, then (b) holds.
\end{proof}

\subsection{Cocktail party graphs}\label{sec:equal}

For the cocktail party graph $G=K_{2,\dots,2}$, we can determine $u_k(G,T)$ for
every type function $T$.
For $(G,T)$, we call a part \emph{conformist} if both of its vertices are conformists, and
\emph{rebel} if both are rebels.

\begin{theorem}\label{thm:size2}
Let $G=K_{2,\dots,2}$ with $m\ge2$ parts, and let $k\ge2$.
\begin{enumerate}[label=\textup{(\roman*)},itemsep=1pt]
  \item If $T$ is not the rebel type function, and $(G,T)$ has $p$ conformist parts
        and $r$ rebel parts, then $u_k(G,T)=\max\{2(p-r-1),0\}$.
  \item If $T$ is the rebel type function, then
        $u_k(G,T)=2\bigl(m+1-2\lceil m/k\rceil\bigr)$.
\end{enumerate}
\end{theorem}

\begin{proof}
(i) A conformist, rebel, or mixed part $V_a$ has $\Delta_a=2$, $-2$, or $0$,
respectively.
All degrees $n-2$ are even, and hence $u_k(G,T)$ is even by
Lemma~\ref{lem:parity}~(a).

\emph{Lower bound.}
We have $u_k(G,T)\ge0$ by Theorem~\ref{thm:bounds}~(i).
If $p\ge1$, then $\eps=(1,\dots,1)$ in Lemma~\ref{lem:lower} gives
$u_k(G,T)\ge\min_{a\in[m]}\sum_{b\in[m]\setminus\{a\}}\Delta_b=2(p-1)-2r$, the minimum being attained
at a conformist part.

\emph{Upper bound.}
Suppose that $t=u_k(G,T)\ge1$.
Then $t\ge2$.
Let $\pi$ be a $t$-AP$(k)$.
If a conformist of $V_a$ and a rebel of $V_b$ with $b\ne a$ take the same
action $g$, then adding $\sum_{c\in[m]\setminus\{a\}}\sigma_c(g)\ge t$ and
$-\sum_{c\in[m]\setminus\{b\}}\sigma_c(g)\ge t$ gives
\begin{equation}\label{eq:size2}
  \sigma_b(g)-\sigma_a(g)\ \ge\ 2t .
\end{equation}
Suppose first that $p\ge1$, let $V_a$ be a conformist part, and let
$g=\gamma_a$.
Then $\sigma_a(g)=2$.
A rebel of a part $V_b$ taking $g$ would give $\sigma_b(g)\ge2+2t>2=n_b$
by~\eqref{eq:size2}.
Hence only conformists of $V_b$ take $g$, and
$\sigma_b(g)\le\Delta_b$.
Hence $t\le\sum_{b\in[m]\setminus\{a\}}\sigma_b(g)\le\sum_{b\in[m]\setminus\{a\}}\Delta_b=2(p-r-1)$.
Suppose now that $p=0$.
Since $T$ is not the rebel type function, some part $V_a$ has $c_a=1$.
Let $g=\gamma_a$.
Then $\sigma_a(g)=0$ by Theorem~\ref{thm:structure}~(iii).
If $\sigma_b(g)=2$ for some $b\ne a$, then a rebel of $V_b$ takes $g$, since
$p=0$, and~\eqref{eq:size2} gives $2\ge2t$, a contradiction.
Therefore $\sigma_b(g)\le0$ for every $b\ne a$, and the conformist of $V_a$ has
utility $\sum_{b\in[m]\setminus\{a\}}\sigma_b(g)\le0<t$, again a contradiction.

Thus $u_k(G,T)\le\max\{2(p-r-1),0\}$, and the lower bound completes the
proof of~(i).

(ii) The lower bound is Proposition~\ref{prop:rebel-partition} with $s=2$.
For the upper bound, let $t=u_k(G,T)$ and let $\pi$ be a $t$-AP$(k)$.
All degrees are $2m-2$, and hence $t$ is even and $h=(2m-2-t)/2$ is an integer.
By Lemma~\ref{lem:utility}, a vertex of $V_a$ that takes the action $i$ has
utility $2m-2-2\sum_{b\in[m]\setminus\{a\}}s_b(i)$, and hence
$\sum_{b\in[m]\setminus\{a\}}s_b(i)\le h$.
Let $x_i$ be the number of vertices that take the action $i$.
If some part has exactly one vertex with the action $i$, then that vertex gives
$x_i-1\le h$.
Otherwise every part that meets $i$ has both of its vertices there, and hence $x_i$
is even and $x_i-2\le h$.
In both cases $x_i\le2\lfloor h/2\rfloor+2$.
Hence $2m=\sum_{i=1}^{k}x_i\le k(2\lfloor h/2\rfloor+2)$, which gives
$\lfloor h/2\rfloor\ge\lceil m/k\rceil-1$, that is,
$h\ge2\lceil m/k\rceil-2$.
Therefore $t=2m-2-2h\le2(m+1-2\lceil m/k\rceil)$.
\end{proof}

\section{Concluding remarks}\label{sec:concluding}

We studied the utility $u_k(G,T)$ of the fashion game on complete multipartite
graphs.
If every part contains a conformist, the positive values of $u_k(G,T)$ are
given by $\Lambda(T)$ (Theorem~\ref{thm:main}).
For $k=2$, both statements of Theorem~\ref{thm:main} hold for every type
function (Proposition~\ref{prop:k2}), and for every fixed $k$, the utility can
be computed in polynomial time (Proposition~\ref{prop:xp}).
The utility is always at least $-2$ (Theorem~\ref{thm:bounds}), and we
determined the utility for complete bipartite graphs and for cocktail party
graphs (Theorems~\ref{thm:bipartite} and~\ref{thm:size2}).

For the rebel type function, the utility is closely related to defective
coloring~\cite{CowenGoddardJesurum1997}.
A rebel $v$ has utility $d_G(v)-2b_\pi(v)$, where $d_G(v)$ is the degree of $v$
and $b_\pi(v)$ is the number of neighbors of $v$ with the action $\pi(v)$.
Hence, if $G$ is $d$-regular, then $u_k(G,T)=d-2D_k(G)$, where $D_k(G)$ is the
minimum of $\max_{v\in V}b_\pi(v)$ over all action profiles $\pi$ with $k$
actions.
Goddard and Xu~\cite[Propositions~5 and~6]{GoddardXu2017} proved that
$D_k(K_{s,\dots,s})=s(\lceil m/k\rceil-1)$ if $k$ divides $m$ or $k=2$.
Therefore the second bound of Proposition~\ref{prop:rebel-partition} is
attained in these cases, and Theorem~\ref{thm:size2}~(ii) proves the case $s=2$
of their conjecture~\cite[Conjecture~2]{GoddardXu2017} for colorings without
fractional defect.
In terms of the minimum number $\chi_h(G)$ of colors in a coloring of $G$ in
which every vertex has at most $h$ neighbors of its own color, studied by Lan
and Lin~\cite{LanLin2021}, Theorem~\ref{thm:size2}~(ii) gives
$\chi_h(K_{2,\dots,2})=\lceil m/(\lfloor h/2\rfloor+1)\rceil$ for every $h\ge0$.
Defective coloring is NP-complete on complete multipartite graphs when the
number of colors is part of the input~\cite[Theorem~6]{BelmonteLampisMitsou2022}.
For a complete multipartite graph that is not regular, however, a lower bound
$t$ on the utilities of the rebels bounds the defect of a vertex of $V_a$ by
$\lfloor(d_a-t)/2\rfloor$, which depends on $a$.

Our results do not give an explicit value of $u_k(G,T)$ in the following
cases.
First, let $m\ge3$, let $G$ not be a cocktail party graph, and let
$u_k(G,T)\le0$.
Then $u_k(G,T)\in\{0,-1,-2\}$ by Theorem~\ref{thm:bounds}, and
Theorem~\ref{thm:bounds} determines the value when, for example, all parts
have even order.
In general, however, we have not determined which of the three values occurs.
Second, let $k\ge3$, let $G$ be neither a complete bipartite graph nor a
cocktail party graph, and let some part consist of rebels only.
If the type function is hybrid, then $\Lambda(T)$ is a lower bound for
$u_k(G,T)$, but the difference $u_k(G,T)-\Lambda(T)$ can be arbitrarily large
(Example~\ref{ex:need-conformist}), and we have not given a formula for
$u_k(G,T)$.
For the rebel type function, Proposition~\ref{prop:rebel-partition} gives a
lower bound, and the value is known only for $k\ge m$, for complete graphs,
for cocktail party graphs, and for $K_{s,\dots,s}$ when $k$ divides $m$ or
$k=2$ (Proposition~\ref{prop:rebel-many}, Remark~\ref{rem:Kn},
Theorem~\ref{thm:size2}, and~\cite{GoddardXu2017}).
In both cases, Proposition~\ref{prop:xp} computes $u_k(G,T)$ for every fixed
$k$, and we have not determined the complexity of computing $u_k(G,T)$ when
$k$ is part of the input.

\section*{Acknowledgments}
Yoshio Sano was supported by JSPS KAKENHI Grant Number JP23K03194 and MEXT
Supporting Pioneering Research through AI for 1,000 Discovery challenges
Program (SPReAD) Japan Grant Number JPMXP1726292712.

\section*{Declaration of generative AI use}
Anthropic Claude was used to assist with preparing an initial draft.
The authors subsequently revised the manuscript and take full responsibility
for its final content.

\end{document}